\documentclass[12pt,english]{amsart}
\usepackage{mathabx}
\usepackage{braket}
\usepackage{bbm}
\usepackage[T1]{fontenc}
\usepackage{amsfonts}
\usepackage{mathrsfs}
\usepackage{stmaryrd}
\usepackage{upgreek}
\usepackage{textcomp}
\usepackage[utf8]{inputenc}

\usepackage{extarrow}
\usepackage{enumerate}
\usepackage{enumitem}
\usepackage{braket}
\usepackage{graphicx}
\usepackage[colorlinks=true, linkcolor=blue]{hyperref}
\usepackage{latexsym}
\usepackage{mathtools}
\usepackage{mathtext}
\usepackage{amsmath}
\usepackage{amssymb}
\usepackage{amsthm}
\usepackage{tikz}
\usepackage{tikz-cd}
\usepackage[all,cmtip]{xy}
\usepackage[mathscr]{eucal}
\usepackage[toc,page]{appendix}
\usepackage{a4wide}
\usepackage[
backend=biber,
style=alphabetic-verb,
isbn=false, doi=false, url=false
]{biblatex}
\AtEveryBibitem{%
  \clearfield{addendum}%
  \clearfield{howpublished}%
}

\usepackage[
    a4paper,
    left=2.5cm,
    right=2.5cm,
    top=2cm,
    bottom=2cm
]{geometry}
\usepackage{csquotes}
\MakeOuterQuote{"}

\usepackage[colorinlistoftodos]{todonotes}
\setuptodonotes{fancyline}
\usepackage{setspace} 

\usetikzlibrary{arrows}
\usetikzlibrary{matrix}
\usetikzlibrary{shapes}
\usetikzlibrary{snakes}
\usetikzlibrary{matrix}

\DeclareMathOperator{\Bi}{\textup{B}}

\DeclareMathOperator{\FEt}{\textup{FÉt}}

\DeclareMathOperator{\Hl}{\textup{H}}

\DeclareMathOperator{\Isosh}{\underline{\textup{Iso}}}

\DeclareMathOperator{\Proj}{\textup{Proj}}

\DeclareMathOperator{\Spec}{\textup{Spec}}

\DeclareMathOperator{\pr}{\textup{pr}}

\theoremstyle{plain}
\newtheorem{thm}{Theorem}[section]
\newtheorem*{thm*}{Theorem}
\newtheorem{lem}[thm]{Lemma}
\newtheorem{cor}[thm]{Corollary}
\newtheorem{prop}[thm]{Proposition}

\theoremstyle{remark}
\newtheorem{rmk}[thm]{Remark} 

\newtheorem*{rmk*}{Remark}
\newtheorem{ex}[thm]{Example}

\theoremstyle{definition}
\newtheorem{defn}{Definition}[section] 

\newtheorem*{const*}{Construction}
\newtheorem{conv}[defn]{Conventions}

\theoremstyle{plain}
\newtheorem{thmI}{Theorem}

\def \reg {{\rm reg}}

\AtEveryBibitem{\clearlist{language}}

\global\long\def\A{\mathbb{A}}

\global\long\def\E{\mathbb{E}}

\global\long\def\N{\mathbb{N}}

\global\long\def\Q{\mathbb{Q}}

\global\long\def\Z{\mathbb{Z}}

\global\long\def\arr{\longrightarrow}

\global\long\def\arrdi#1{\xlongrightarrow{#1}}

\global\long\def\id{\textup{id}}

\global\long\def\odi#1{\mathcal{O}_{#1}}

\newcommand{\G}{{\mathbb G}}

\newcommand{\M}{{\mathbb M}}
\renewcommand{\P}{{\mathbb P}}

\newcommand{\sA}{{\mathcal A}}

\newcommand{\sC}{{\mathcal C}}

\newcommand{\sO}{{\mathcal O}}

\newcommand{\sS}{{\mathcal S}}

\newcommand{\sX}{{\mathcal X}}

\newcommand{\Div}{{\rm Div}}

\newcommand{\Ess}{{\rm EFin}}

\newcommand{\Fdiv}{{\rm Fdiv}}

\newcommand{\Hom}{{\rm Hom}}

\newcommand{\Vect}{\text{\sf Vect}}

\begin{document}
\title[Root stacks and fundamental gerbes]{Generalized \(F\)-divided sheaves on
root stacks}

\author{Lei Zhang}
\email{zhanglei85@mail.sysu.edu.cn}
\address{Sun Yat-Sen University,
    School of Mathematics (Zhuhai),\newline
    Zhuhai, 
    Guangdong Province, China}

\thanks{The author was partially supported by the General Program of the National Natural Science Foundation of China (Grant No.~12671059) and the Guangdong Basic and Applied Basic Research Foundation (Grant No.~2025A1515012175).
}
\date{\today}

\makeatletter 
\providecommand\@dotsep{5} 
\makeatother 

\setcounter{section}{0}
\begin{abstract}
Let \(D\) be a normal crossings divisor on a proper normal
geometrically connected scheme \(X\) over a perfect field \(k\) of
characteristic \(p>0\). We characterize Borne's tame fundamental gerbe of \(X\)
in terms of the essentially finite generalized
\(F\)-divided sheaves on \(X\setminus D\) that extend to a finite root
stack of \((X,D)\). For \(X=\P_k^1\) and \(D=\{0,\infty\}\), these sheaves are precisely the direct sums of
Kummer lines. 
\end{abstract}

\maketitle

\section*{Introduction}

Let \(X\) be a proper normal geometrically connected scheme over a perfect
field \(k\) of characteristic \(p>0\), let \(D\subset X\) be a normal
crossings divisor, and put \(U=X\setminus D\). 
When \(D=(D_i)_{i\in I}\) has simple normal crossings, Borne identifies vector bundles on
each root stack \(\sX_{\mathbf{r}}\) with parabolic bundles
\(\operatorname{Par}_{1/\mathbf{r}}(X,D)\) of weight denominators
\(\mathbf{r}\), for each tuple of positive integers
\(\mathbf{r}\coloneqq (r_i)_{i\in I}\).
\cites{BorneParabolic07}[Thm.~2.4.7]{BorneRoots}.
As \(\mathbf r\) varies, the essentially finite parabolic bundles
\(\operatorname{EFPar}(X,D)\) form
a Tannakian category whose Tannaka group with respect to evaluation
at \(x\in U(k)\) is Borne's tame fundamental group scheme \(\pi^D(X,x)\)
(cf.~\cite[Thm.~5.2.2 and Def.~5.2.4]{BorneRoots}). When \(D\) has normal crossings, set \(\Pi^D_{X/k}\coloneqq\varprojlim_{r\geq 1}\Pi^N_{\sX_r/k}\),
where \(\Pi^N\) denotes the Nori fundamental gerbe, \(\sX_r\) is the root
stack of level \(r\) for \((X,D)\) (see \S\ref{sec:roots-gerbes}), and the
limit is ordered by divisibility. Borne and Vistoli's
logarithmic parabolic correspondence \cite[Thm.~6.1]{BV12} and their theory of
the Nori gerbe \cite[Prop.~3.9 and Thm.~7.9]{BV15} identify the category \(\Vect(\Pi^D_{X/k})\) of
vector bunldes on \(\Pi^D_{X/k}\) with the category \(\operatorname{EFPar}(X,D)\).

Esnault and Hogadi introduced generalized \(F\)-divided sheaves on smooth
varieties over a perfect field under the name of generalized stratified bundles
\cite[Def.~3.2 and Cor.~3.5]{EH2012}. In the formulation of \cite{TZ2}, a
generalized \(F\)-divided sheaf of height \(i\) on a \(k\)-stack \(Y\) is a vector
bundle \(V\) together with an \(F\)-divided structure on \((F_Y^i)^*V\),
where \(F_Y\) is the absolute Frobenius \cite[Def.~1.1]{TZ2}.
Taking the filtered colimit over \(i\geq0\) gives the category
\(\Fdiv_\infty(Y/k)\) of all generalized \(F\)-divided sheaves (see \S\ref{sec:fdiv-image}). When
\(Y\) is a geometrically connected and reduced algebraic
stack of finite type over \(k\),  \(\Fdiv_\infty(Y/k)\)
is a Tannakian category over \(k\) (cf.~\cite[Thm.~II]{TZ1}). The aim of this
note is to provide an interpretation of \(\Vect(\Pi^D_{X/k})\) in terms of generalized
\(F\)-divided sheaves.

The open immersions \(U\hookrightarrow\sX_r\) induce
\(Q\colon\Pi^N_{U/k}\to\Pi^D_{X/k}\). Composing the pullback \(Q^*\) with the tensor
equivalence \(\Theta_U\colon\Vect(\Pi^N_{U/k})\xrightarrow{\simeq}
\Ess(\Fdiv_\infty(U/k))\) of
\cite[Thm.~1.13 and Rem.~1.14]{TZ2} gives the functor
\[
\Phi\coloneqq\Theta_U\circ Q^*\colon\Vect(\Pi^D_{X/k})\arr
\Ess(\Fdiv_\infty(U/k)).
\]Here \(\Ess(\sC)\) denotes the full subcategory of objects
with finite monodromy gerbe (essentially finite objects)
in the Tannakian category \(\sC\).

\begin{thmI}\phantomsection\label{thm:image}
The functor \(\Phi\) is fully faithful, and its essential image is
closed under subobjects and quotients. Let
\(\M\in\Ess(\Fdiv_\infty(U/k))\),
let \(\Gamma_{\M}\) be its finite monodromy gerbe, and let
\(u_{\M}\colon U\to\Gamma_{\M}\) be the induced morphism.
The following conditions are equivalent.
\begin{enumerate}[label={\rm (\arabic*)}]
\item \(\M\) belongs to the essential image of \(\Phi\).
\item The monodromy morphism
\(\Pi^N_{U/k}\to\Gamma_{\M}\) factors through \(Q\).
\item \(u_{\M}\) extends to a morphism
\(\sX_r\to\Gamma_{\M}\) for some \(r\).
\item \(\M\) extends to an object of
\(\Fdiv_\infty(\sX_r/k)\) for some \(r\).
\end{enumerate}
Every extension in (4) is essentially finite on the same \(\sX_r\).
\end{thmI}

For \(X=\P^1_k\) and \(D=\{0,\infty\}\), the essential image consists
precisely of finite direct sums of Kummer lines
(Corollary~\ref{cor:kummer-lines}).
Example~\ref{ex:additive-extension} gives a nonsplit extension of the
unit object by itself on \(U\) outside this image. Thus the essential
image need not be closed under extensions.

\bigskip

\noindent\textbf{Acknowledgements.} I would like to thank Heer Zhao for numerous
discussions on log schemes. I would also like to thank Niels Borne for very helpful
discussions.

\vspace{10pt}

\noindent\textbf{Use of AI.}
Commercial LLMs were used solely for literature search, language polishing, and helping the author understand specific technical points, such as the Borne–Vistoli logarithmic parabolic correspondence. The main idea was conceived before AI tools were used and does not rely on them. The author assumes full responsibility for the mathematical content, proofs, and references.

\section{Root stacks and fundamental gerbes}
\label{sec:roots-gerbes}

Let \(k\) be a perfect field of characteristic \(p>0\), and let
\(X\) be a proper, normal, geometrically connected \(k\)-scheme.
Let \(D\subset X\) be a normal crossings divisor
(cf.~\cite[\href{https://stacks.math.columbia.edu/tag/0CBN}{0CBN}]{stacks-project}). Our convention
is that \(X\) is regular along \(D\), and that, \'etale locally at each
point of \(D\), the divisor is a union of distinct divisors whose local
equations form part of a regular system of parameters. Put \(U=X\setminus D\), with
\(j\colon U\hookrightarrow X\).

Write \(M=\odi{X}\cap j_*\odi{U}^\times\) for the
divisorial logarithmic structure on the \'etale site of \(X\), and put
\(\overline M=M/\odi{X}^\times\). Its characteristic monoid
at a geometric point with \(q\) local branches is \(\N^q\).
Let \(L\colon\overline M\to\Div_X\) be the associated
Deligne--Faltings structure of \cite[Thm.~3.6]{BV12}.
For a positive integer \(r\), define
\[
\sX_r=\sqrt[r]{(X,D)}
\coloneqq X^{(\frac1r\overline M)/\overline M},
\qquad \rho_r\colon\sX_r\arr X,
\]
using the logarithmic root construction of
\cite[Def.~4.16]{BV12}. Thus an object over \(T\to X\) is an
extension of the pulled-back Deligne--Faltings structure from
\(\overline M|_T\) to \(\frac1r\overline M|_T\), together with
an identification of its restriction with the original structure.
This definition incorporates the descent of the local branches.

Explicitly, on an \'etale chart \(V=\Spec A\to X\) on
which \(D\) has branches with equations \(f_1,\ldots,f_q\),
\cite[Props.~4.13 and~4.18]{BV12} gives
\begin{equation}\label{eq:local structure of root stacks}
\sX_r\times_X V\simeq
\left[
\Spec A[z_1,\ldots,z_q]/(z_i^r-f_i)_{i=1}^q
\,\big/\,\mu_r^q
\right].
\end{equation}
Here the \(i\)-th factor scales \(z_i\). The projection restricts to
an isomorphism over \(U\); write
\(j_r\colon U\hookrightarrow\sX_r\) for the resulting open
immersion. If \(r\mid s\), restriction along
\(\frac1r\overline M\subseteq\frac1s\overline M\) gives
\(\sX_s\to\sX_r\). On branch charts it takes the
\(s\)-th roots to their \((s/r)\)-th powers.
When \(D\) has simple normal crossings, this is the simultaneous
\(r\)-th root of its components. These common root orders are
cofinal among all tuples of root orders in that case.
All torsors are for the fppf topology. Limits of stacks or gerbes
and filtered colimits of categories are understood in the
\(2\)-categorical sense.

\begin{lem}\label{lem:root-geometry}
Each \(\sX_{r}\) is a proper normal tame algebraic
stack over \(k\), with coarse moduli space \(X\). It is geometrically
connected and geometrically reduced. In particular, it is inflexible
and pseudo-proper over \(k\).
\end{lem}

\begin{proof}
Normality can be checked \'etale locally over \(X\). Choose an affine
\'etale chart \(V=\Spec A\to X\) around a boundary
point, with local branch equations \(f_1,\ldots,f_q\). Since \(k\)
is perfect and these equations are part of a regular system of
parameters, after shrinking the chart they extend to \'etale
coordinates on \(V\). Consequently the map
\(f=(f_1,\ldots,f_q)\colon V\to\A_k^q\) is smooth.
Put \(T=\G_{m,k}^q\), with coordinates \(t_i\), and let
\(h\colon V\times T\to\A_k^q\) send the coordinate \(x_i\)
to \(f_it_i\). This map is smooth: it factors as the smooth map
\(f\times\id_T\), the automorphism
\((x_i,t_i)\mapsto(x_it_i,t_i)\), and the smooth projection to
\(\A_k^q\).

Put \(\sA\coloneqq[\A_k^q/T]\), let \(a\colon\A_k^q\to\sA\) be the quotient map, and let
\(F_r\colon\sA\to\sA\) be induced by coordinatewise \(r\)-th powers on both \(\A_k^q\) and \(T\).
By \cite[Props.~4.13 and~4.18]{BV12}, the lower square in the following diagram is \(2\)-cartesian.
The upper square is obtained by pulling back the atlas \(a\) along the second projection.
\[
\begin{array}{ccc}
    P & \arrdi{\qquad} & \A_k^q \\[2pt]
\big\downarrow && \big\downarrow{\scriptstyle a} \\[2pt]
\sX_r\times_X V & \arrdi{\pr_2} & \sA \\[2pt]
\big\downarrow && \big\downarrow{\scriptstyle F_r} \\[2pt]
V & \arrdi{\ a\circ f\ } & \sA .
\end{array}
\]
The outer rectangle identifies an \(S\)-point of \(P\) with \(v\in V(S)\),
\(z\in\A_k^q(S)\), and \(t\in T(S)\) such that \(z_i^r=t_i f_i(v)\) for
every \(i\). Indeed, \(t\) specifies the isomorphism in \(\sA(S)\) from
\(f(v)\) to \(z^r\). Thus \(P\) identifies with \(Z\coloneqq(V\times
T)\times_{h,\,\A_k^q,\,(-)^r}\A_k^q\). Since \(a\) is a
\(T\)-torsor, so is its pullback \(Z\to\sX_r\times_X V\), giving
\(\sX_r\times_X V\simeq[Z/T]\) (see also \cite[Rem.~4.14]{BV12} for a
more general statement).
The map \(Z\to\A_k^q\) is a base change of \(h\), so
\(Z\) is smooth over \(k\). Since \(T\) is smooth, \(Z\) is a
smooth atlas of the quotient. This proves that \(\sX_r\)
is smooth near the boundary for every \(r\), including orders
divisible by \(p\). Away from the boundary it is the normal scheme
\(U\). Thus \(\sX_r\) is normal.

On each branch chart, put
\(
B=A[z_1,\ldots,z_q]/(z_i^r-f_i)_{i=1}^q.
\)
The monomials \(\prod_i z_i^{a_i}\), with \(0\leq a_i<r\),
form an \(A\)-basis of \(B\), with distinct degrees in
\((\Z/r\Z)^q\). Hence \(B^{\mu_r^q}=A\).
Since \(\mu_r^q\) is finite locally free,
\cite[Thm.~4.1]{Rydh13} identifies \(V\) with the geometric
and categorical quotient. Since being a coarse moduli space is
\'etale local on the target \cite[Lem.~4.3.5]{Alper23},
\(X\) is the coarse moduli space of \(\sX_r\).
The groups \(\mu_r^q\) are diagonalizable and hence linearly reductive.
Moreover, \cite[Prop.~4.19]{BV12} proves that
\(\rho_r\) is proper, quasi-finite, and of finite presentation,
and that \(\sX_r\) is tame. It is proper over \(k\),
because \(X\) is proper.

The underlying topological space of each geometric base change of
\(\sX_r\) is that of the corresponding base change of
\(X\), so \(\sX_r\) is geometrically connected.
It is clearly reduced, so geometrically reduced, as \(k\) is perfect. Inflexibility follows from
\cite[Prop.~5.5(b)]{BV15}. Properness implies pseudo-properness
\cite[Exam.~1.7]{ABETZ2017}.
\end{proof}

The Nori fundamental gerbe \(Y\to\Pi^N_{Y/k}\) of an inflexible
\(k\)-stack \(Y\) is universal for morphisms from \(Y\) to finite
\(k\)-stacks \cite[Def.~5.1 and Thm.~5.7]{BV15}.
It exists for all \(\sX_r\) by Lemma~\ref{lem:root-geometry}
and for \(U\) by \cite[Prop.~5.5(b)]{BV15}. The canonical maps \(U\to\Pi^N_{\sX_r/k}\) makes the limit
\(\Pi^D_{X/k}=\varprojlim_r\Pi^N_{\sX_r/k}\) nonempty, so it is a profinite gerbe
\cite[Prop.~3.7]{BV15}.
The universal property induces \(Q\colon \Pi^N_{U/k}\to \Pi^D_{X/k}\).

Write \(\Ess(\sX_r)\) for the category of essentially finite vector
bundles on \(\sX_r\) in the sense of \cite[Def.~7.7]{BV15}.
Then \cite[Prop.~3.9 and Thm.~7.9]{BV15} give a tensor equivalence
\(
\Vect(\Pi^D_{X/k})
\xrightarrow{\simeq}\varinjlim_r\Ess(\sX_r).
\)
By the logarithmic parabolic correspondence
\cite[Thm.~6.1]{BV12}, these are the parabolic bundles corresponding
to essentially finite vector bundles at some finite root level.
For the simple normal crossings case, see Borne's parabolic
construction \cite[Thm.~2.4.7 and \S5]{BorneRoots}.

\section{Finite morphisms and restriction to a dense open}

\begin{lem}\label{lem:sections}
Let \(\sS\) be a normal locally Noetherian algebraic stack,
let \(V\subseteq\sS\) be a dense open substack, and let
\(Z\to\sS\) be representable and finite.
Every section over \(V\) extends uniquely to a section over
\(\sS\).
\end{lem}

\begin{proof}
First suppose that \(\sS=\Spec A\) is integral,
and write \(Z=\Spec B\). A section over \(V\) gives an
\(A\)-algebra homomorphism
\(
B\arr\operatorname{Frac}(A).
\)
Its image is integral over \(A\), hence contained in \(A\).
The resulting section agrees with the given one on \(V\), since
they agree generically and \(V\) is reduced. This also proves
uniqueness. 

The assertion for normal schemes follows by gluing over integral
affine opens. For an algebraic stack, choose a smooth scheme atlas.
It is normal, and the inverse image of \(V\) is dense because smooth
morphisms are open. The extensions on the atlas agree on its relation
space by uniqueness, checked on a smooth scheme atlas of that space.
They therefore descend to the required section.
\end{proof}

Following \cite[Def.~4.1]{BV15}, we call an algebraic \(k\)-stack
\(\Gamma\) \emph{finite} if its diagonal \(\Delta_{\Gamma/k}\) is finite and there exists a finite \(k\)-scheme \(U\) together with a faithfully flat morphism \(U\to\Gamma\). A finite \(k\)-gerbe is an fppf gerbe over \(k\) that is finite in this sense.

\begin{prop}\label{prop:finite-restriction}
In the setting of Lemma~\ref{lem:sections}, suppose that
\(\sS\) is a \(k\)-stack.
\begin{enumerate}[label=\textup{(\roman*)}]
\item For every finite \(k\)-stack \(\Gamma\), restriction
\[
\Hom_k(\sS,\Gamma)
\arr\Hom_k(V,\Gamma)
\]
is fully faithful.
\item For a finite gerbe \(\Gamma\), a morphism
\(f\colon\sS\to\Gamma\) is Nori-reduced if and only if
\(f|_V\) is Nori-reduced.
\end{enumerate}
\end{prop}

\begin{proof}
For (i), let \(f,g\colon\sS\to\Gamma\). The isomorphisms
from \(f\) to \(g\) are the sections of the finite representable
morphism \(\Isosh_\Gamma(f,g)\to\sS\).
Lemma~\ref{lem:sections} therefore gives full faithfulness.

For (ii), we first observe that, for a faithful morphism of finite
gerbes \(\Delta\to\Gamma\), restriction induces an equivalence between
the groupoids of factorizations of \(f\colon\sS\to\Gamma\) and
of \(f|_V\) through \(\Delta\). A factorization includes a specified
\(2\)-isomorphism to the given morphism. Indeed, the faithful morphism
\(\Delta\to\Gamma\) is representable and finite: after a field
extension it has the form \(\Bi H\to\Bi G\) for a closed subgroup scheme
\(H\subseteq G\), with finite fiber \(G/H\). Thus these factorizations
are the sections of \(\sS\times_\Gamma\Delta\to\sS\),
and Lemma~\ref{lem:sections} applies.

Recall that a morphism to \(\Gamma\) is Nori-reduced if every
factorization through a faithful morphism of finite gerbes
\(\Delta\to\Gamma\) forces that morphism to be an equivalence
\cite[Def.~5.10]{BV15}. The factorization criterion proves (ii).
\end{proof}

%

\section{The quotient gerbe and its extension property}

A morphism of affine gerbes is a \emph{quotient} if it makes the
source a relative gerbe over the target. We use Borne and Vistoli's
criteria for such morphisms \cite[Props.~3.10 and~3.11]{BV19}, where a
quotient is called locally full.

\begin{prop}\label{thm:quotient}The canonical morphism \(Q\colon\Pi^N_{U/k}\to\Pi^D_{X/k}\) is a quotient.
Moreover, for every finite \(k\)-stack \(\Gamma\) and every \(r\in\N^+\), the natural functor
\begin{equation}\label{eq:finite level r}
\Hom_k(\sX_r,\Gamma)
\arr\Hom_k(U,\Gamma)
\end{equation}
is fully faithful, with essential image the morphisms \(U\to\Gamma\)
that extend to \(\sX_r\). By passing to the limit, one gets a fully faithful
functor
\begin{equation}\label{eq:pass to the limit}
    \Hom_k(\Pi^D_{X/k},\Gamma)\simeq
\varinjlim_r\Hom_k(\sX_r,\Gamma)
\arr\Hom_k(U,\Gamma)\simeq \Hom_k(\Pi^N_{U/k},\Gamma)
\end{equation} 
with essential image the maps \(U\to\Gamma\) that extend to some \(\sX_r\).
\end{prop}

\begin{proof} 
Borne and Vistoli present \(\Pi^N_{\sX_r/k}\) as the inverse
limit of the finite gerbes \(\Delta\) equipped with a Nori-reduced map
\(\sX_r\to\Delta\) \cite[proof of Thm.~5.7]{BV15}.
By Proposition~\ref{prop:finite-restriction}(ii), each induced map
\(U\to\Delta\) is Nori-reduced.  Thus each
\(\Pi^N_{U/k}\to\Delta\) is a quotient. Applying
\cite[Prop.~3.11]{BV19} first to the finite gerbes for each
\(r\) and then to the root levels proves that \(Q\) is a quotient.
The full faithfulness of \eqref{eq:finite level r} follows from
    Proposition \ref{prop:finite-restriction}(i). The left most equivalence of
    \eqref{eq:pass to the limit} follows from \cite[Prop.~3.8]{BV15}.
\end{proof}

When \(X\) is smooth and \(D=(D_i)_{i\in I}\) is a simple
normal crossings divisor,
Otabe proves that the canonical morphism
\(\Pi^N_{U/k}\to\Pi^N_{\sX_{\mathbf r}/k}\) is a quotient for every
tuple \(\mathbf r=(r_i)_{i\in I}\) of positive
integers \cite[Prop.~4.7]{Otabe21}.


\begin{rmk}[The pro-\'etale quotient]\label{rmk:prime-to-p}
Let \(\Pi^{D,(p')}_{X/k}\) be the limit restricted to orders prime to
\(p\). The same quotient argument gives
\[
\Pi^N_{U/k}\arr\Pi^D_{X/k}
\arr\Pi^{D,(p')}_{X/k}
\]
with both arrows quotients. If \(r=p^a m\) and \(p\nmid m\), the
\(p^a\)-power maps induces a universal homeomorphism \(\sX_r\to
\sX_m\). Indeed, this can be seen étale locally on the branches of \(D\) via
\eqref{eq:local structure of root stacks}. Put \(U_n\coloneqq\Spec
A[z_1,\ldots,z_q]/(z_i^n-f_i)_{i=1}^q\). 
The natural exact sequence of fppf-sheaves \(0\to\mu_{p^a}^q\to\mu_{r}^q\to\mu_{m}^q\to
0\) induces an equivalence 
\[
    U_m\times_{[U_m/\mu_m^q]}[U_r/\mu_r^q]\simeq[U_r/\mu_{p^a}^q].
\]
Over the étale chart \(U_m\to[U_m/\mu_m^{\,q}]\), the transition morphism is
identified with \([U_r/\mu_{p^a}^{\,q}]\to U_m\). Both the quotient map
\(U_r\to[U_r/\mu_{p^a}^{\,q}]\) and its composite with the projection to
\(U_m\) are representable universal homeomorphisms. By \cite[Def. 4.18 and Rem. 4.26]{Behrend03} and étale descent, pullback along \(\mathcal X_r\to\mathcal X_m\) induces an equivalence of étale topoi. For every finite étale \(k\)-stack \(\Gamma\), it therefore induces an equivalence of groupoids
\[
\operatorname{Hom}_k(\mathcal X_m,\Gamma)\xrightarrow{\ \sim\ }\operatorname{Hom}_k(\mathcal X_r,\Gamma).
\]
Passing to the filtered colimit of these mapping groupoids shows that \(\Pi^D_{X/k}\to\Pi^{D,(p')}_{X/k}\) induces an equivalence on maximal pro-étale quotients

The colimit of these categories of covers at prime-to-\(p\) levels
is the category of finite Kummer \'etale covers \(
\operatorname{KCov}(X,M_D)
\) of the divisorial log
scheme \((X,M_D)\)
\cites[Rem.~1.14 and \S2.19]{OlssonKummer22}
[Thm.~6.22]{TalpoVistoli18}[Prop.~2.22]{TalpoLogHomotopy26}.
On the regular locus \(X_\reg\) of \(X\), which contains \(D\), this log
structure is log regular. There the Fujiwara--Kato comparison
\cite[Thm.~7.6]{IllusieLog02} identifies \(\operatorname{KCov}(X_\reg,M_D)\) by restriction
with \(\FEt^{\rm tame}_D(U_\reg)\) -- finite \'etale covers of
\(U_\reg\coloneqq X_\reg\cap U\) tamely ramified at the
generic points of \(D\). Gluing with the covers on \(U\), where the
log structure is trivial, gives the same comparison for \(X\).
This recovers Borne's
finite \'etale comparison in the simple normal crossings case
\cite[Prop.~3.2.2]{BorneRoots}.
\end{rmk}

\section{Generalized \texorpdfstring{\(F\)}{F}-divided sheaves}
\label{sec:fdiv-image}

Let \(k\) be a perfect field of characteristic \(p>0\), let \(Y\) be a
\(k\)-stack, and write \(F\colon Y\to Y\) for its absolute Frobenius.
An \(F\)-divided sheaf \(\E=(E_j,\sigma_j)_{j\geq0}\) consists of
vector bundles \(E_j\) on \(Y\) and isomorphisms
\(\sigma_j\colon F^*E_{j+1}\simeq E_j\). A morphism
\(b\colon\E\to\E'\) is a family of maps \(b_j\colon E_j\to E'_j\)
satisfying \(b_j\circ\sigma_j=\sigma'_j\circ F^*b_{j+1}\).

A generalized \(F\)-divided sheaf of height \(i\geq0\) in the sense
of \cite[Def.~1.1]{TZ2} is a triple \((V,\E,\lambda)\), where \(V\)
is a vector bundle on \(Y\), \(\E\) is an \(F\)-divided sheaf, and
\(\lambda\colon (F^i)^*V\simeq E_0\). A morphism of triples is a pair
\((a,b)\), with \(a\colon V\to V'\) and \(b\colon\E\to\E'\), such that
\(b_0\circ\lambda=\lambda'\circ(F^i)^*a\).
These triples form the category \(\Fdiv_i(Y/k)\). At height zero, forgetting \(V\) and \(\lambda\)
identifies \(\Fdiv_0(Y/k)\) with the category \(\Fdiv(Y/k)\) of
ordinary \(F\)-divided sheaves (cf.~\cite[Def.~1.1]{Gi75}, \cite[\S 2.2.1]{dS2007}).

The transition \(\Fdiv_i(Y/k)\to\Fdiv_{i+1}(Y/k)\) sends
\((V,\E,\lambda)\) to \((V,F^*\E,F^*\lambda)\) and \((a,b)\) to
\((a,F^*b)\), with \(F^*\) applied termwise. We set
\(\Fdiv_\infty(Y/k)\coloneqq\varinjlim_{i\geq0}\Fdiv_i(Y/k)\).
If \(Y\) admits a representable fpqc covering by a reduced scheme, these
transitions are fully faithful \cite[Rem.~1.2]{TZ2}. Indeed, \(F^*\)
on \(\Fdiv(Y/k)\) has the shift \((E_j)_j\mapsto(E_{j+1})_j\) as a
quasi-inverse, so the ordinary \(F\)-divided part of a morphism lifts
uniquely. The compatibility with \(\lambda\) can be checked after
Frobenius pullback, since Frobenius is injective on the
reduced covering. This applies to \(U\) and, by Lemma~\ref{lem:root-geometry},
to every \(\sX_r\).

Suppose now that \(Y\) is a reduced inflexible algebraic stack of
finite type over \(k\), and let \(\pi_Y\colon Y\to\Pi^N_{Y/k}\)
be its Nori fundamental gerbe. For a finite \(k\)-gerbe
\(\Gamma\), the functor \(\omega_\Gamma\colon\Fdiv_\infty(\Gamma/k)\to
\Vect(\Gamma)\) sending \((V,\E,\lambda)\) to \(V\) and \((a,b)\) to \(a\)
is a tensor
equivalence \cite[Cor.~III and Prop.~2.1]{TZ2}.
Every vector bundle on \(\Pi^N_{Y/k}\) is of the form \(q^*W\) for a
finite gerbe quotient \(q\colon\Pi^N_{Y/k}\to\Gamma\) and a vector
bundle \(W\) on \(\Gamma\). Define
\(
\Theta_Y(q^*W)
\) to be the pullback along \(Y\to\Gamma\) of the object
\(\omega_\Gamma^{-1}(W)\).
The functors \(\omega_\Gamma\) commute with pullback. This gives the natural tensor equivalence
\[\Theta_Y\colon\Vect(\Pi^N_{Y/k})\simeq\Ess(\Fdiv_\infty(Y/k))\]
of \cites[Thms.~I and~II]{TZ1}[Thm.~1.13 and Rem.~1.14]{TZ2}.

\begin{ex}\label{ex:fdiv-projective-space}
Suppose first that \(k=\bar k\). By Gieseker, every object of
\(\Fdiv_0(\P^n_k/k)\) is trivial \cite[Thms.~1.3 and~2.2]{Gi75}.
For a height-\(i\) triple \((V,\E,\lambda)\), this makes
\((F^i)^*V\simeq E_0\) trivial. Thus \(V\) is numerically flat and
hence trivial on \(\P^n_k\) by \cite[Prop.~8.2]{Langer11}.
Since \(\Hl^0(\P^n_k,\sO)=k\), the matrix of \(\lambda\) is constant,
so the triple is trivial.


Now let \(k\) be perfect,  write
\(\pi\colon \P^n_k\to\Spec k\) for the structure morphism.
Let \((V,\E,\lambda)\) be a triple of height \(i\).
By the algebraically closed case, \(V\) and all the \(E_j\) become
trivial over \(\bar k\). For each of these bundles \(W\), flat base
change for global sections shows that the evaluation map
\(\pi^*\Hl^0(\P^n_k,W)\to W\) becomes an isomorphism over \(\bar k\),
hence is already an isomorphism over \(k\).
Since \(\Hl^0(\P^n_k,\sO_{\P^n_k})=k\), pullback along \(\pi\) is fully faithful
on vector spaces. It commutes with Frobenius pullback, so the maps
\(\sigma_j\) and \(\lambda\), as well as all morphisms of triples,
descend uniquely to \(\Spec k\). Thus \(\pi^*\) induces a tensor
equivalence \(\Vect(k)\simeq\Fdiv_\infty(k/k)\simeq\Fdiv_\infty(\P^n_k/k)\).
\end{ex}

\begin{proof}[Proof of Theorem \ref{thm:image}]
Proposition~\ref{thm:quotient} and
\cite[Prop.~3.10]{BV19} give full faithfulness of \(\Phi\)
and closure under subobjects, hence under quotients by duality.
The tensor subcategory generated by \(\M\) lies in this
image exactly when its Tannaka gerbe \(\Gamma_{\M}\)
is a quotient of \(\Pi^D_{X/k}\) through which the monodromy morphism
factors. This proves (1)\(\Leftrightarrow\)(2).
Proposition~\ref{thm:quotient} applied to \(\Gamma_{\M}\)
gives (2)\(\Leftrightarrow\)(3). For (3)\(\Rightarrow\)(4),
pull back the representation defining \(\M\) along the
extension to \(\sX_r\) and use the tensor equivalence above.

Suppose (4) holds, and denote the extension by \(\overline{\M}\).
By \cite[Thm.~I]{TZ2}, a finite flat surjection \(T\to U\)
trivializes \(\M\). The composite \(T\to\sX_r\) is
dominant and of finite type and trivializes \(\overline{\M}\).
The root stack is normal, hence geometrically unibranch, and is
reduced and inflexible by Lemma~\ref{lem:root-geometry}. Therefore
\cite[Thm.~II]{TZ2} makes \(\overline{\M}\) essentially
finite. Thus 
\(\exists W\in\Vect(\Pi^N_{\sX_r/k})\) with
\(\overline{\M}=\Theta_{\sX_r}(W)\), so \(\M=\overline{\M}|_U=\Theta_{U}(W|_U)\), proving (1).
%
\end{proof}

\section{Kummer lines and extensions of the unit}
\label{sec:example}

Let \(S=k[X_0,X_1]\) with its standard grading, and write \(Y\)
and \(X\) for the source and target copies of \(\Proj S=\P^1_k\).
For \(r\geq1\), the \(k\)-algebra map \(S\to S\) given by
\(X_i\mapsto X_i^r\) sends \(S_m\) into \(S_{rm}\). It is graded
as a map \(S\to S^{(r)}\), where \(S^{(r)}_m=S_{rm}\).
Since the sections \(X_0^r,X_1^r\) have no common zero, this map
defines \(f_r\colon Y\to X\) via \(\Proj S^{(r)}\simeq\Proj S\)
(cf.~\cite[\href{https://stacks.math.columbia.edu/tag/0B5J}{0B5J}]{stacks-project}).
Let \(D=\{0,\infty\}\) with \(0=V_+(X_1)\), \(\infty=V_+(X_0)\),
and put \(U=X\setminus D=\Spec k[t,t^{-1}]\), where \(t=X_1/X_0\)
on \(X\).

Let \(\mu_r\) act on \(Y\) by the graded coaction
\(X_0\mapsto X_0\otimes1\), \(X_1\mapsto X_1\otimes x\), where
\(k[\mu_r]=k[x]/(x^r-1)\).
Since \(x\) is a unit in \(k[\mu_r]\), the action \(Y\times_k\mu_r\to Y\) is
globally defined
(cf.~\cite[\href{https://stacks.math.columbia.edu/tag/01MY}{01MY}]{stacks-project}).
Then
\(\sX_r=\sqrt[r]{(X,D)}\simeq[Y/\mu_r]\) over \(X\).
Indeed, on the two standard
opens of \(X\), the roots are given by \(z^r=t\) and
\((z^{-1})^r=t^{-1}\), with \(z=X_1/X_0\) on \(Y\). The two
characters are inverse and the root charts agree over \(U\).
Under this identification the morphism \([Y/\mu_r]\to X\) induced
by \(f_r\) is the coarse moduli morphism \(\rho_r\) of
Lemma~\ref{lem:root-geometry}.

\begin{lem}\label{lem:kummer-gerbe}
Let \(c_r\colon\sX_r\to\Bi\mu_r\) classify the quotient torsor
\(q_r\colon Y\to[Y/\mu_r]\). Then \(c_r\) is canonically identified with the Nori fundamental
gerbe \(\sX_r\to\Pi^N_{\sX_r/k}\).
\end{lem}

\begin{proof}
Let \(V\) be an essentially finite bundle on \(\sX_r\).
By Example~\ref{ex:fdiv-projective-space}, \(\Pi^N_{Y/k}\simeq\Spec k\).
Thus \(q_r^*V\) is trivial and
the evaluation map
\(\odi{Y}\otimes_k\Hl^0(Y,q_r^*V)\to q_r^*V\) is an isomorphism.
However, the evaluation map is the base change of the adjunction map
\(c_r^*{c_r}_*V\to V\) along \(q_r\). It follows that
\(c_r^*{c_r}_*V\xrightarrow{\cong} V\). Similarly, for every
\(W\in\Vect(\Bi\mu_r)\), the unit \(W\to(c_r)_*c_r^*W\) becomes an isomorphism
after pullback along the universal torsor \(\Spec k\to\Bi\mu_r\), since \(H^0(Y,\mathcal O_Y)=k\). Hence \(c_r^*\) is
a tensor equivalence \(\Vect(\Bi\mu_r)\simeq\Ess(\sX_r)\). It follows from
\cite[Thm.~7.9]{BV15} and Tannaka duality that
\(c_r\) is the fundamental gerbe.
\end{proof}

Put \(u_r\coloneqq c_r|_U\colon U\to\Bi\mu_r\). It classifies the
torsor \(z^r=t\) with action \(z\cdot\zeta=z\zeta\).
Write \(\pi_U\colon U\to\Pi^N_{U/k}\) for the canonical morphism and
\(\bar u_r\colon\Pi^N_{U/k}\to\Bi\mu_r\) for the morphism with
\(\bar u_r\circ\pi_U\simeq u_r\) given by its universal property.
For \(a/r\in\tfrac1r\Z/\Z\), let \(V_{a/r}\) be the universal line
bundle of weight \(a/r\) on \(\Bi\mu_r\), classified by the morphism
\(\Bi\mu_r\to\Bi\G_m\) induced by \(\zeta\mapsto\zeta^a\).
Set \(
\mathbb L_{a/r}\coloneqq\Theta_U(\bar u_r^*V_{a/r})
\in\Ess(\Fdiv_\infty(U/k))\).
For \(r\mid s\), the homomorphism \(q_{s,r}\colon\mu_s\to\mu_r\),
\(\zeta\mapsto\zeta^{s/r}\), induces the inclusion
\(\tfrac1r\Z/\Z\subseteq\tfrac1s\Z/\Z\) on character groups.
Thus \((\Bi q_{s,r})^*V_{a/r}\simeq V_{(as/r)/s}\).
Since \(\Bi q_{s,r}\circ\bar u_s\simeq\bar u_r\), we obtain
\(\mathbb L_{a/r}\simeq\mathbb L_{(as/r)/s}\). We write
\(\mathbb L_\chi\) for the resulting Kummer line of weight
\(\chi\in\Q/\Z\).

\begin{cor}\label{cor:kummer-lines}
Let \(\M\) be an essentially finite generalized \(F\)-divided sheaf on
\(U\). It extends to \(\sX_r=\sqrt[r]{(X,D)}\) if and only if it is a
direct sum of Kummer lines \(\mathbb L_\chi\) with \(r\chi=0\).
\end{cor}

\begin{proof}
By Theorem \ref{thm:image}, an extension at level \(r\)
is essentially finite there. By Lemma~\ref{lem:kummer-gerbe} its
restriction to \(U\) therefore comes from a \(\mu_r\)-representation
via \(u_r\). Its weight spaces give a direct sum of Kummer lines
with weights in \(\tfrac1r\Z/\Z\). Conversely, each \(V_{a/r}\)
gives an extension of \(\mathbb L_{a/r}\) at level \(r\).
\end{proof}

\begin{ex}\label{ex:additive-extension}
On \(\A^1_k=\Spec k[t]\), let \(\M\) be the following triple
\[ 
    \left(E=\sO_X^{\oplus 2},\mathbbm{1}\oplus \mathbbm{1},\lambda=N(-t)\coloneqq
    \bigl(\begin{smallmatrix}1&-t\\0&1\end{smallmatrix}\bigr)\colon F_X^*E\to
\mathbbm{1}_0\oplus\mathbbm{1}_0  \right)
\]
The first basis vector and projection to the second coordinate give an
exact sequence \(0\to\mathbbm{1}\to\M\to\mathbbm{1}\to0\). The sequence remains nonsplit on \(U\). Indeed, by full faithfulness of the transition functors, a splitting on \(U\) would already exist at height one. Such a splitting would be given by a pair \((a,b)\) with \(a=(h,1)^{\mathrm t}\) and \(b_0=(c,1)^{\mathrm t}\), where \(h\in k[t,t^{-1}]\) and \(c\in k\). Compatibility with \(\lambda\) gives \(h^p-t=c\), a contradiction upon differentiation.

The \(\alpha_p\)-torsor \(f\colon Y\coloneqq \Spec k[t,y]/(y^p-t)\to \A^1_k\) trivializes
\(\M\). On \(Y\), the map
\(N(y)=\bigl(\begin{smallmatrix}1&y\\0&1\end{smallmatrix}\bigr)\colon  E\to E\)
induces an isomorphism \(\mathbbm{1}_Y\oplus\mathbbm{1}_Y\xrightarrow{\cong}f^*\M\) in
\(\Fdiv_\infty(Y)\), since \(N(-t)F^*N(y)=I\). 
The identity \(N(y)^{-1}N(y+a)=N(a)\) shows that the descent datum is given by
the faithful representation \(a\mapsto N(a)\) of \(\alpha_p\). In particular,
\(\M\) is essentially finite.
Since the extension remains nonsplit on \(U\) and \(\alpha_p\) has no proper
nontrivial subgroup scheme, both \(\mathbb M\) and \(\mathbb M|_U\) have
monodromy gerbe \(\Bi\alpha_p\).
By Corollary~\ref{cor:kummer-lines} the essential image of \(\Phi\)
is semisimple. Hence \(\M|_U\) extends to no \(\sX_r\) with \(r\geq 1\),
although its subobject and quotient both extend already to \(\P^1_k\).
In particular, the essential image of
\(\Phi\) need not be closed under
extensions, even among essentially finite objects. 
\end{ex}

\begingroup
\renewcommand*{\bibfont}{\footnotesize}
\setlength{\emergencystretch}{1em}
\printbibliography
\endgroup
\end{document}